\documentclass[11pt,reqno,a4paper]{amsart}
\usepackage{amsmath,amssymb}
\usepackage[hmargin=26mm,vmargin=20mm]{geometry}
\usepackage[hidelinks,bookmarksnumbered]{hyperref}
\hypersetup{pdftitle={The exponential base of the Bohnenblust-Hille inequality for qudits},
 pdfsubject={The asymptotic order of the exponential base},
 pdfauthor={Daniel M. Pellegrino and Eduardo V. Teixeira}}
\newtheorem{theorem}{Theorem}

\newtheorem{lemma}{Lemma}[section]

\numberwithin{equation}{section}
\allowdisplaybreaks[1]
\newcommand{\op}{\mathrm{op}}
\newcommand{\E}{\mathbb E}
\newcommand{\C}{\mathbb C}
\newcommand{\R}{\mathbb R}
\newcommand{\HH}{\mathcal H}
\newcommand{\FF}{\mathcal F}
\newcommand{\XX}{\mathcal X}
\newcommand{\MM}{\mathcal M}
\newcommand{\SSS}{\mathcal S}
\newcommand{\DD}{\mathcal D}

\newcommand{\BB}{\mathcal B}
\newcommand{\Id}{\mathrm{Id}}
\newcommand{\Tr}{\operatorname{Tr}}
\newcommand{\ii}{\mathrm i}
\newcommand{\abs}[1]{\left|#1\right|}
\newcommand{\nn}[1]{\left\|#1\right\|}
\newcommand{\ip}[2]{\langle #1,#2\rangle}
\newcommand{\arxiv}[1]{\href{https://arxiv.org/abs/#1}{arXiv:#1}}
\title[The exponential base of the qudit inequality]{The exponential base of the
Bohnenblust--Hille inequality for qudits}
\author{Daniel M. Pellegrino}
\author{Eduardo V. Teixeira}
\date{}
\begin{document}
\raggedbottom
\begin{abstract}
Answering a question of Defant and Galicer, we show that the
exponential base in the Bohnenblust--Hille inequality for qudits
has order $K^{1/4}$ as the local dimension $K$ tends to infinity.
For each $d\ge1$, the best constant uniform in the number of sites
and in the choice of orthonormal local basis containing the identity lies
between $c^d K^{(d+3)/4}$ and $C^d K^{(d+3)/4}$, where $c,C>0$ are
absolute constants. These estimates hold both for supports of size
exactly $d$ and for supports of size at most $d$.

\end{abstract}
\maketitle

\section{Introduction}

The classical Bohnenblust--Hille inequality \cite{BH,NPSR} asserts
that for each positive integer $d$ there is a constant $B_d$ such that
\[
 \left(\sum_{i_1,\ldots,i_d=1}^N
 |T(e_{i_1},\ldots,e_{i_d})|^{\frac{2d}{d+1}}\right)^{\frac{d+1}{2d}}
 \le B_d\|T\|
\]
for every positive integer $N$ and every real $d$-linear form
$T$ on $\ell_\infty^N\times\cdots\times\ell_\infty^N$. Here
$e_1,\ldots,e_N$ are the canonical unit vectors of $\ell_\infty^N$,
and $\|T\|$ is the supremum of $|T|$ on the product of the unit balls.
We write $p_d=2d/(d+1)$.

For the matrix inequalities, let $K\ge2$ and $n\ge1$ be integers
and write $M_K=M_K(\C)$ for the algebra of complex $K\times K$ matrices. For $D=(d_{ij})\in M_r(\C)$
and $E\in M_s(\C)$, the tensor product $D\otimes E$ is the Kronecker
product
\[
 D\otimes E=
 \begin{pmatrix}
 d_{11}E&\cdots&d_{1r}E\\
 \vdots&\ddots&\vdots\\
 d_{r1}E&\cdots&d_{rr}E
 \end{pmatrix}\in M_{rs}.
\]
For column vectors $u\in\C^r$ and $v\in\C^s$, the vector
$u\otimes v=(u_i v_j)_{1\le i\le r,\,1\le j\le s}$ belongs to
$\C^{rs}$, with the pairs $(i,j)$ in lexicographic order.
We use the standard notation
\[
 V^{\otimes n}=\underbrace{V\otimes\cdots\otimes V}_{n\text{ factors}}
\]
for a vector space $V$. The algebra $M_K^{\otimes n}\cong M_{K^n}$
acts on $(\C^K)^{\otimes n}\cong\C^{K^n}$ by
\[
 (D_1\otimes\cdots\otimes D_n)(u_1\otimes\cdots\otimes u_n)
 =D_1u_1\otimes\cdots\otimes D_nu_n
\]
for $D_j\in M_K(\C)$ and $u_j\in\C^K$ (see \cite[Section 1.1]{Watrous}).
The $n$ factors of $(\C^K)^{\otimes n}$ are called \emph{sites};
$\|A\|_{\op}$ denotes the operator norm on this Hilbert space.

For $K=2$, the space $(\C^2)^{\otimes n}$ describes a system of $n$
qubits. The Pauli basis $\mathcal P$ of $M_2(\C)$ consists of the matrices
\[
 \sigma_0=I_2,\quad
 \sigma_1=\begin{pmatrix}0&1\\1&0\end{pmatrix},\quad
 \sigma_2=\begin{pmatrix}0&-\ii\\\ii&0\end{pmatrix},\quad
 \sigma_3=\begin{pmatrix}1&0\\0&-1\end{pmatrix},
\]
where $I_2$ is the identity matrix. Write $[n]=\{1,\ldots,n\}$.
For $\alpha\in\{0,1,2,3\}^n$, put
\[
 \sigma_\alpha=\sigma_{\alpha_1}\otimes\cdots\otimes\sigma_{\alpha_n},
 \qquad \operatorname{supp}\alpha=\{v\in[n]:\alpha_v\ne0\}.
\]
The matrices $\sigma_\alpha$ form an orthonormal basis for the
normalized Hilbert--Schmidt inner product
$\langle A,B\rangle=2^{-n}\Tr(B^*A)$, where $B^*$ is the conjugate
transpose of $B$ and $\Tr$ is the trace. Every $A\in M_2(\C)^{\otimes n}$
therefore has the expansion
\[
 A=\sum_{\alpha\in\{0,1,2,3\}^n}\widehat A_{\mathcal P}(\alpha)\sigma_\alpha,
 \qquad \widehat A_{\mathcal P}(\alpha)=2^{-n}\Tr(\sigma_\alpha^*A).
\]
The Bohnenblust--Hille inequality for qubits takes the form
\[
 \left(\sum_{|\operatorname{supp}\alpha|\le d}
 |\widehat A_{\mathcal P}(\alpha)|^{p_d}\right)^{1/p_d}
 \le B_d^{\mathrm q}\|A\|_{\op},
 \qquad A=\sum_{|\operatorname{supp}\alpha|\le d}
 \widehat A_{\mathcal P}(\alpha)\sigma_\alpha,
\]
with $B_d^{\mathrm q}$ independent of $n$. Rouz\'e, Wirth and
Zhang \cite{RWZ} conjectured this inequality in connection with the
problem of learning quantum observables, and Huang, Chen and
Preskill \cite{HCP} proved it as part of a more general result.

More generally, $(\C^K)^{\otimes n}$ describes a system of $n$
qudits of local dimension $K$. We follow the terminology and notation
of Defant and Galicer \cite[Sections 2.2 and 3]{DG}, using the normalized
Hilbert--Schmidt inner product:
\[
 \tau_K(X)=K^{-1}\Tr X,\qquad \tau(A)=K^{-n}\Tr A,\qquad
 \ip{A}{B}=\tau(B^*A),\quad \|A\|_2=\tau(A^*A)^{1/2}.
\]
In place of $\mathcal P$ we take any orthonormal basis
$\BB=(U_0,\ldots,U_m)$ of $M_K$ for the normalized Hilbert--Schmidt
inner product, with
\[
 m=K^2-1,\qquad U_0=I,\qquad \tau_K(U_b^*U_a)=\delta_{ab}.
\]
For $\alpha\in\{0,\ldots,m\}^n$ define $\operatorname{supp}\alpha$
as above and put
\[
 U_\alpha=\bigotimes_{v=1}^n U_{\alpha_v},\qquad
 \widehat A_{\BB}(\alpha)=\tau(U_\alpha^*A),\qquad
 \|\widehat A_{\BB}\|_{\ell_p}=
 \left(\sum_\alpha|\widehat A_{\BB}(\alpha)|^p\right)^{1/p}
 \quad(1\le p<\infty).
\]
Grouping the terms of the orthonormal expansion by support gives
\[
 A=\sum_\alpha\widehat A_{\BB}(\alpha)U_\alpha
   =\sum_{S\subseteq[n]}A_S,\qquad
 A_S=\sum_{\operatorname{supp}\alpha=S}\widehat A_{\BB}(\alpha)U_\alpha .
\]
Let $M_K^0=\ker\tau_K$. Since $U_0=I$, we have
$\operatorname{span}\{U_1,\ldots,U_m\}=(\C I)^\perp=M_K^0$.
Thus $A_S$ is the orthogonal projection of $A$ onto
\[
 \bigotimes_{v=1}^n V_v,\qquad
 V_v=\begin{cases}M_K^0,&v\in S,\\ \C I,&v\notin S,\end{cases}
\]
so $A_S$ is independent of $\BB$ and $(A^*)_S=(A_S)^*$. In terms of
this decomposition,
\begin{align*}
 A\text{ has \emph{exact $d$-support}}&\iff A=\sum_{|S|=d}A_S,\\
 A\text{ is \emph{$d$-local}}&\iff A=\sum_{|S|\le d}A_S .
\end{align*}
The Bohnenblust--Hille inequality for exact $d$-support reads
\begin{equation}\label{qudit}
 \left(\sum_{|\operatorname{supp}\alpha|=d}
             |\widehat A_{\BB}(\alpha)|^{\,2d/(d+1)}\right)^{(d+1)/(2d)}
 \le C_{d,K}\|A\|_{\op},
 \qquad A=\sum_{|S|=d}A_S .
\end{equation}
Here $C_{d,K}$ denotes the
least constant valid for every $n\ge d$ and every orthonormal basis
$\BB$ of $M_K$ containing the identity.

Similarly, $C_{\le d,K}$ denotes the least constant for which
every $d$-local operator satisfies
\[
 \left(\sum_{|\operatorname{supp}\alpha|\le d}
      |\widehat A_{\BB}(\alpha)|^{p_d}\right)^{1/p_d}
 \le C_{\le d,K}\|A\|_{\op},
 \qquad A=\sum_{|S|\le d}A_S .
\]
Both constants are uniform in $n$ and in the choice of the local basis.
The exponential base is
\[
 \beta(K)=\limsup_{d\to\infty} C_{d,K}^{1/d}.
\]

For qubits, restriction to diagonal matrices recovers the
Bohnenblust--Hille inequality on the Boolean cube. Defant, Masty\l{}o
and P\'erez \cite{DMP} obtained constants
subexponential in the degree. Eskenazis and Ivanisvili \cite{EI}
applied this result to the problem of learning low-degree functions.

Volberg and Zhang \cite{VZ} gave another proof of the qubit inequality
with an exponential bound in $d$. Becker, Slote, Volberg and Zhang
\cite{BSVZ} subsequently lowered the upper bound for the asymptotic
exponential base to $\sqrt3$. A construction of Slote \cite{Slote}
shows that exponential growth is unavoidable even for $K=2$ when
nondiagonal matrices are allowed.

Slote, Volberg and Zhang \cite{SVZ} extended the noncommutative
inequality to qudits using the Gell-Mann and Heisenberg--Weyl
bases. Their reductions lead, respectively, to the Boolean cube
\cite{DMP} and to products of cyclic groups \cite{SVZcyclic}.
See also Klein, Slote, Volberg and Zhang \cite{KSVZ} for the related
dimension-independent Remez inequalities.

Defant and Galicer \cite[Theorems 3.1 and 3.12]{DG} obtained bounds
uniform over all orthonormal local bases containing the identity and
showed that
\[
 cK^{1/4}\le\beta(K)\le CK^{1/2}
\]
with absolute constants $c,C>0$. At the end of Section~3.7 of
\cite{DG} (\arxiv{2609.13084v3}), they ask the following question.

\emph{What is the asymptotic order of $\beta(K)$ as $K\to\infty$?}

We answer their question by proving that $\beta(K)$ has order
$K^{1/4}$, as suggested by their lower bound.

\begin{theorem}\label{main}
There are absolute constants $c,C>0$ such that, for every $K\ge2$,
\[
 cK^{1/4}\le\beta(K)\le CK^{1/4}.
\]
\end{theorem}

For fixed $d$, we also obtain the sharp power of $K$, both for
operators of exact $d$-support and for $d$-local operators.

\begin{theorem}\label{finite}
For every $K\ge2$ and $d\ge1$,
\[
 c^d K^{(d+3)/4}\le C_{d,K}\le C_{\le d,K}\le C^d K^{(d+3)/4},
\]
where $c,C>0$ are absolute constants.
\end{theorem}

The lower bound in Theorem~\ref{main} is due to Defant and Galicer.
For the lower bound in Theorem~\ref{finite} we refine their construction
\cite[Section 3.7]{DG}, inspired by Slote \cite{Slote}.
The following weighted inequality yields the upper bounds.

\begin{theorem}\label{weighted}
There is an absolute constant $C>0$ such that, for $n\ge r\ge1$,
$K\ge2$, $A=\sum_{|S|=r} A_S\in M_K^{\otimes n}$ and nonnegative
numbers $(b_S)_{|S|=r}$,
\[
 \sum_{|S|=r} b_S\|A_S\|_2
 \le C^r\|A\|_{\op}
     \max_{v\in[n]}\left(\sum_{\substack{|S|=r\\v\in S}} b_S^2\right)^{1/2}.
\]
\end{theorem}

Sections~\ref{proofA} and~\ref{proofB} contain the proofs of
Theorems~\ref{main} and~\ref{finite}, respectively.
Theorem~\ref{weighted} is proved in the last three sections.

The letters $c$ and $C$ denote positive absolute constants which
may vary from one occurrence to the next.

\section{Preliminaries}\label{prelim}

For $E\subseteq[n]$ write
\[
 M_K^{\otimes E}=\bigotimes_{v\in E}M_K,\qquad
 (\C^K)^{\otimes E}=\bigotimes_{v\in E}\C^K,
\]
with the empty tensor products equal to $\C$. On $M_K^{\otimes E}$
the normalized trace is $K^{-|E|}\Tr$. Tensor factors are grouped
using the canonical permutations of the sites.

Let $E_1,\ldots,E_r$ be a partition of $[n]$ into nonempty blocks.
We identify a tuple in
$E_1\times\cdots\times E_r$ with the set of its entries. Thus
\[
 \XX=E_1\times\cdots\times E_r
 =\{S\subseteq[n]\colon |S\cap E_\ell|=1\ \text{for all }\ell\}.
\]
Following \cite[Section 3.4]{DG}, we call $S$ \emph{block-transversal}
if $S\in\XX$. An operator is block-transversal if all its nonzero
components have block-transversal supports. We use the following
seminorm form of the operator decoupling of Defant and Galicer
\cite[Lemma 3.10]{DG}, adapted there from \cite{DGMMM}.
\begin{lemma}\label{blocks}
Let $N$ be a seminorm on the space of operators
$A=\sum_{|S|=r}A_S$ in $M_K^{\otimes n}$. Suppose that
$N(A)\le M\|A\|_{\op}$ for every block-transversal operator $A$, with the same $M$ for all partitions.
Then $N(A)\le (2e)^r M\|A\|_{\op}$ on the whole space.
\end{lemma}

\begin{proof}
Label the sites independently and uniformly in $[r]$, and let
$E_\ell$ consist of the sites labelled $\ell$. For $E\subseteq[n]$, let
$\mathcal T_E$ take the normalized partial trace over $E$ and
reinsert the identities there, so that
\[
 \mathcal T_E(D_1\otimes\cdots\otimes D_n)
 =\bigotimes_{v=1}^n D'_v,\qquad
 D'_v=\begin{cases}\tau_K(D_v)I,&v\in E,\\D_v,&v\notin E.\end{cases}
\]
The map $\mathcal T_E$ is contractive in operator norm, since the
partial trace is an average of compressions to the vectors of an
orthonormal basis. Put
\[
 A'=\prod_{\ell=1}^r(\Id-\mathcal T_{E_\ell})A.
\]
Then $\|A'\|_{\op}\le2^r\|A\|_{\op}$. Since $\mathcal T_E A_S$
is zero if $S$ meets $E$ and is $A_S$ otherwise, a component $A_S$
is retained precisely when all labels on $S$ are distinct. In particular $A'=0$
if some block is empty. The probability of retaining $A_S$ is
$r!/r^r$, so that $\E A'=(r!/r^r)A$. Hence
\[
 N(A)\le\frac{r^r}{r!}\,\E N(A')
 \le (2e)^r M\|A\|_{\op}.\qedhere
\]
\end{proof}

For a family $\SSS$ of $r$-element subsets of $[n]$, call
$b=(b_S)_{S\in\SSS}$ admissible if $b_S\ge0$ and
$\sum_{S\ni v}b_S^2\le1$ for every $v\in[n]$. For $a_S\ge0$ put
\[
 W(a)=\max_{b\ \mathrm{admissible}}\sum_{S\in\SSS}a_S b_S .
\]
The maximum exists since $r\ge1$ and the admissible arrays form a
compact set. Extending $a$ by zero to a larger family of $r$-element
sets leaves $W(a)$ unchanged. For $a_S=\|A_S\|_2$,
Theorem~\ref{weighted} asserts that $W(a)\le C^r\|A\|_{\op}$.
\begin{lemma}\label{weights}
For each nonnegative array $a=(a_S)_{S\in\SSS}$ there are
$\lambda_1,\ldots,\lambda_n\ge0$ and an admissible array $b$ such that
\begin{equation}\label{opt}
 a_S=b_S\sum_{v\in S}\lambda_v,\qquad
 \lambda_v>0\ \Longrightarrow\ \sum_{S\ni v}b_S^2=1,\qquad
 W(a)=\sum_{v=1}^n\lambda_v.
\end{equation}
One may take $b_S=0$ when $a_S=0$. Moreover, one can choose
$\rho(S)\in S$ for each $S\in\SSS$ so that
\begin{equation}\label{choice}
 \sum_{v=1}^n\left(\sum_{\rho(S)=v}a_S^2\right)^{1/2}\le r W(a).
\end{equation}
\end{lemma}

\begin{proof}
For $\lambda\in[0,\infty)^n$ put $l_S=\sum_{v\in S}\lambda_v$ and
minimize
\[
 f(\lambda)=\sum_{v=1}^n\lambda_v+\sum_{S:\,a_S>0}\frac{a_S^2}{l_S},
\]
where a zero denominator gives $+\infty$. The function is finite at
$(1,\ldots,1)$, is lower semicontinuous and has bounded sublevel sets.
At a minimizer put $b_S=a_S/l_S$ if $a_S>0$ and $b_S=0$ otherwise.
The derivatives at this point satisfy
\[
 \frac{\partial f}{\partial\lambda_v}
 =1-\sum_{\substack{S\ni v\\a_S>0}}\frac{a_S^2}{l_S^2}
 =1-\sum_{S\ni v}b_S^2 .
\]
The derivative vanishes for $\lambda_v>0$ and the right derivative is nonnegative
for $\lambda_v=0$. This gives admissibility and the first two assertions
of \eqref{opt}. For any admissible $b'$,
\[
 \sum_S a_S b'_S
 =\sum_v\lambda_v\sum_{S\ni v}b_S b'_S\le\sum_v\lambda_v
\]
by Cauchy--Schwarz, with equality for $b'=b$.
Finally choose $\rho(S)$ where $\lambda_v$ is largest on $S$. Then
\[
 \left(\sum_{\rho(S)=v}a_S^2\right)^{1/2}
 \le r\lambda_v\left(\sum_{\rho(S)=v}b_S^2\right)^{1/2}
 \le r\lambda_v.
\]
Summation proves \eqref{choice}.
\end{proof}

A random sign takes the values $1$ and $-1$ with equal probability.
\begin{lemma}\label{sign}
Let $I_1,\ldots,I_s$ be finite sets, and let
$(\epsilon_{k,i})_{1\le k\le s,\,i\in I_k}$ be independent random
signs. For vectors $z_\alpha$ in a real or complex Hilbert space put
\[
 Z=\sum_{\alpha\in I_1\times\cdots\times I_s}
       \epsilon_{1,\alpha_1}\cdots\epsilon_{s,\alpha_s}z_\alpha,
 \qquad M^2=\sum_\alpha\|z_\alpha\|^2 .
\]
Then $\E\|Z\|^2=M^2$ and
\[
 \E\|Z\|^4\le3^s M^4,\qquad \E\|Z\|\ge3^{-s/2}M.
\]
\end{lemma}

\begin{proof}
The products of signs are orthonormal. For one family of signs,
squaring the identity
\[
 \nn{\sum_i\epsilon_i z_i}^2
 =\sum_i\|z_i\|^2+2\sum_{i<j}\epsilon_i\epsilon_j
                 \operatorname{Re}\ip{z_i}{z_j}
\]
and taking expectations gives
\[
 \E\nn{\sum_i\epsilon_i z_i}^4
 \le M^4+4\sum_{i<j}\|z_i\|^2\|z_j\|^2\le3M^4 .
\]
For $s>1$ write $Z=\sum_i\epsilon_{1,i}Z_i$, where
\[
 Z_i=\sum_{\alpha_2,\ldots,\alpha_s}
 \epsilon_{2,\alpha_2}\cdots\epsilon_{s,\alpha_s}
 z_{i,\alpha_2,\ldots,\alpha_s}.
\]
With the last $s-1$ families fixed, apply the preceding estimate
to the first family and then the induction hypothesis to $(Z_i)_i$
in the Hilbert direct sum. This gives
\[
 \E\|Z\|^4
 \le 3\E\left(\sum_i\|Z_i\|^2\right)^2
 \le 3\cdot3^{s-1}
 \left(\sum_{\alpha_2,\ldots,\alpha_s}\sum_i
 \|z_{i,\alpha_2,\ldots,\alpha_s}\|^2\right)^2=3^sM^4 .
\]
By H\"older's inequality with exponents $3/2$ and $3$,
\[
 M^2=\E\big(\|Z\|^{2/3}\|Z\|^{4/3}\big)
 \le(\E\|Z\|)^{2/3}(\E\|Z\|^4)^{1/3}
 \le 3^{s/3}M^{4/3}(\E\|Z\|)^{2/3}.
\]
For $M>0$, we divide by $M^{4/3}$ and raise both sides to the power
$3/2$ to obtain the desired estimate. The case $M=0$ is immediate.

\end{proof}

\section{Proof of Theorem~\ref{main}}\label{proofA}

The lower bound follows from \cite[Theorem 3.12]{DG}, so it suffices
to deduce from Theorem~\ref{weighted} that
\begin{equation}\label{exactupper}
 C_{d,K}\le C^d K^{(d+3)/4}\qquad(d\ge1,\ K\ge2).
\end{equation}
Removing $j$ sites from different supports $S$ may leave the same
set $R$. For $A=\sum_{|S|=d}A_S$ put
$a_S=\|A_S\|_2$ and group the corresponding terms by setting, for
$0\le j<d$,
\begin{equation}\label{cdef}
 c_R^{(j)}=\left(\sum_{\substack{|S|=d\\S\supseteq R}}a_S^2
           \right)^{1/2}\qquad (|R|=d-j).
\end{equation}
Thus $c^{(0)}=a$. When $d=2$, for example,
$c_{\{v\}}^{(1)}=(\sum_{u\ne v}\|A_{\{u,v\}}\|_2^2)^{1/2}$.
We claim that
\begin{equation}\label{goal}
 W(c^{(j)})\le C^d K^{j/2}\|A\|_{\op}.
\end{equation}
The case $j=0$ is Theorem~\ref{weighted}. For $j\ge1$ each factor
$\sqrt K$ comes from the following estimate on a single block.

Let $E$ be a block. If $X\in M_K$, denote by $X^{(v)}$ the operator
on $(\C^K)^{\otimes E}$ which acts as $X$ at $v$ and as the identity
elsewhere. Put
\[
 \mathcal E_E=\left\{\sum_{v\in E} X_v^{(v)}\colon
           X_v\in M_K,\ \Tr X_v=0\ \text{for all }v\in E\right\}.
\]
A Rademacher version of the two-Steinhaus scalarization in
\cite[Section 3.1]{DG} is the random linear functional
$f\colon\mathcal E_E\to\C$ defined, for
$X=\sum_{v\in E}X_v^{(v)}\in\mathcal E_E$, by
\begin{equation}\label{f}
 f(X)=\frac1{\sqrt K}\sum_{v\in E}\sum_{p,q=1}^K
             \epsilon_{v,p}\delta_{v,q}(X_v)_{pq},
\end{equation}
where all signs are independent. The matrices $X_v$ are uniquely determined,
since the summands belong to orthogonal support subspaces.

\begin{lemma}\label{one}
Let $E'$ be a set of sites disjoint from $E$ and
$F\in\mathcal E_E\otimes M_K^{\otimes E'}$ (thus every nonzero
support component of $F$ meets $E$ in exactly one site).
Then $F'=(f\otimes\Id)F\in M_K^{\otimes E'}$ satisfies
\[
 \|F'\|_{\op}\le4\sqrt K\|F\|_{\op},\qquad
 \E\|F'\|_2\ge\tfrac13\|F\|_2 .
\]
\end{lemma}

\begin{proof}
By \cite[Lemma 3.7]{DG},
\begin{equation}\label{single}
 \sum_{v\in E}\|X_v\|_{\op}\le4\nn{\sum_{v\in E} X_v^{(v)}}_{\op}
 \qquad(\Tr X_v=0).
\end{equation}
If the $X_v$ are Hermitian, the interval between the least and
greatest eigenvalues of $X_v$ contains zero. Its length therefore
dominates $\|X_v\|_{\op}$. The largest eigenvalue of the sum is the
sum of the largest eigenvalues, by taking a tensor product of
eigenvectors. The same holds for the smallest eigenvalues. Thus the
sum of the lengths is at most $2\|X\|_{\op}$. Applying this argument
to the two Hermitian parts of $X$ gives \eqref{single}.

Put $\epsilon_v=(\epsilon_{v,p})_{p=1}^K$ and
$\delta_v=(\delta_{v,q})_{q=1}^K$. By \eqref{single},
\[
 |f(X)|\le \frac1{\sqrt K}\sum_{v\in E}
 \|\epsilon_v\|_{\ell_2}\|X_v\|_{\op}\|\delta_v\|_{\ell_2}
 =\sqrt K\sum_{v\in E}\|X_v\|_{\op}
 \le4\sqrt K\|X\|_{\op}.
\]
For unit vectors $\xi,\eta$ on the remaining factors, set
\[
 X=(I\otimes\eta^*)F(I\otimes\xi).
\]
Then $X$ is in the domain of $f$, $\|X\|_{\op}\le\|F\|_{\op}$ and
$\eta^* F'\xi=f(X)$. Taking the supremum proves the first estimate.

For the second, let $e_{pq}\in M_K$ be the matrix with entry $1$
at $(p,q)$ and zero elsewhere. Write
\[
 F=\sum_{v\in E}\sum_{p,q=1}^K e_{pq}^{(v)}\otimes Z_{v,pq},
 \qquad \sum_{p=1}^K Z_{v,pp}=0\quad(v\in E),
\]
where the $Z_{v,pq}$ act on the remaining factors. For each $v$,
\eqref{f} applies to the entire sum over $p,q$, which has partial
trace zero at $v$, rather than to the individual diagonal matrix
units, which have nonzero trace. Since the sums for different $v$
are orthogonal and $\|e_{pq}\|_2^2=1/K$,
\[
 \|F\|_2^2=\frac1K\sum_{v,p,q}\|Z_{v,pq}\|_2^2,\qquad
 F'=\frac1{\sqrt K}\sum_{v,p,q}\epsilon_{v,p}\delta_{v,q}Z_{v,pq}.
\]
Apply Lemma~\ref{sign} with two families of signs in the
Hilbert--Schmidt space of the remaining factors. The coefficient of
$\epsilon_{v,p}\delta_{w,q}$ is zero for $v\ne w$. This gives
$\E\|F'\|_2\ge\|F\|_2/3$.
\end{proof}

Fix $1\le j<d$. For each admissible array
$w=(w_R)_{|R|=d-j}$, the sum $\sum_R w_R c_R^{(j)}$ is a seminorm
of $A$, by the triangle inequality in a Hilbert direct sum. Its
maximum over $w$ is also a seminorm. By Lemma~\ref{blocks} it
suffices to prove \eqref{goal} for a block-transversal operator $A$ with respect to
$E_1,\ldots,E_d$.

Put $\XX=E_1\times\cdots\times E_d$. Fix a set $J\subseteq[d]$
of $j$ block indices and write
$T=\bigcup_{\ell\in J}E_\ell$ and
$\mathcal R_J=\prod_{\ell\notin J}E_\ell$. Apply independent copies
of \eqref{f} on the blocks in $J$ and denote the resulting operator
on $[n]\setminus T$ by $A_J$. By Lemma~\ref{one},
\[
 \|A_J\|_{\op}\le(4\sqrt K)^j\|A\|_{\op}.
\]
Fix $R\in\mathcal R_J$ and list $J=\{\ell_1,\ldots,\ell_j\}$.
Before evaluation the components which contribute to $(A_J)_R$
are exactly those with $S\supseteq R$. Put
\[
 F_0=\sum_{\substack{S\in\XX\\S\supseteq R}}A_S,\qquad
 F_k=(f_{\ell_k}\otimes\Id)F_{k-1}\quad(1\le k\le j),
\]
where $f_{\ell_k}$ is the copy of \eqref{f} on $E_{\ell_k}$.
Orthogonality gives $\|F_0\|_2=c_R^{(j)}$. The evaluations leave the
factors outside $T$ unchanged, so $F_j=(A_J)_R$.

Let $\E_k$ denote expectation over the signs in $E_{\ell_k}$.
Fix the signs in the first $k-1$ blocks. Each support of $F_{k-1}$
still meets $E_{\ell_k}$ in exactly one site. Lemma~\ref{one} gives
$\E_k\|F_k\|_2\ge\|F_{k-1}\|_2/3$. Averaging also over the preceding
signs and repeating the estimate, we obtain
\[
 \E\|(A_J)_R\|_2=\E\|F_j\|_2
 \ge\tfrac13\E\|F_{j-1}\|_2
 \ge\cdots\ge 3^{-j}\|F_0\|_2=3^{-j}c_R^{(j)} .
\]

The restriction of $w$ to $\mathcal R_J$, extended by zero to the
other $(d-j)$-element subsets of $[n]\setminus T$, is admissible.
Theorem~\ref{weighted} gives
\[
 \sum_{R\in\mathcal R_J}w_R c_R^{(j)}
 \le3^j\E\sum_{R\in\mathcal R_J} w_R\|(A_J)_R\|_2
 \le 3^j C^{d-j}(4\sqrt K)^j\|A\|_{\op}.
\]
Every $R$ with $c_R^{(j)}>0$ misses exactly $j$ blocks, and hence
belongs to exactly one $\mathcal R_J$. Summing over the
$\binom dj\le2^d$ possible sets $J$ and maximizing over $w$ gives
\eqref{goal} for these blocks. Lemma~\ref{blocks} contributes at
most a further factor $(2e)^d$, which we absorb into $C^d$.

By \eqref{goal} we can order the sites of each
$d$-element set $S$ as follows. For $j=0,\ldots,d-1$, apply
Lemma~\ref{weights} to $c^{(j)}$. It gives a choice $\rho_j(R)\in R$
for every $(d-j)$-element set $R$ such that
\begin{equation}\label{choicebound}
 \sum_v\left(\sum_{\rho_j(R)=v}(c_R^{(j)})^2\right)^{1/2}
 \le (d-j)W(c^{(j)})\le C^d K^{j/2}\|A\|_{\op}.
\end{equation}
Starting with $R_0=S$, choose $v_0(S)=\rho_0(S)$ and remove this site
from $S$. Continue recursively, setting
\[
 v_j(S)=\rho_j(R_j),\qquad R_{j+1}=R_j\setminus\{v_j(S)\}
 \qquad(0\le j<d).
\]
For instance, if $d=3$ and $\rho_0(\{1,2,3\})=2$,
$\rho_1(\{1,3\})=3$, the order is $(2,3,1)$.

Put $a_S$ at position $(v_0(S),\ldots,v_{d-1}(S))$ in an array on
$[n]^d$ and fill all other positions with zeros. Distinct sets give
distinct positions. In the $j$th coordinate, the sum of squares
corresponding to the value $v$ satisfies
\[
 \sum_{S:\,v_j(S)=v}a_S^2
 \le \sum_{R:\,\rho_j(R)=v}\ \sum_{S\supseteq R}a_S^2
 =\sum_{R:\,\rho_j(R)=v}(c_R^{(j)})^2,
\]
since $R_j\subseteq S$. By \eqref{choicebound} and Blei's inequality
\cite{Blei} in the form of \cite[Lemma 3.4]{DG},
\begin{align*}
 \left(\sum_{|S|=d}\|A_S\|_2^{p_d}\right)^{1/p_d}
 &\le\prod_{j=0}^{d-1}\left[
       \sum_v\left(\sum_{S:\,v_j(S)=v} a_S^2\right)^{1/2}
       \right]^{1/d}\\
 &\le C^d\|A\|_{\op}\prod_{j=0}^{d-1} K^{j/(2d)}
 = C^d K^{(d-1)/4}\|A\|_{\op}.
\end{align*}
Here the exponent of $K$ is
$\frac{1}{2d}(0+1+\cdots+(d-1))=(d-1)/4$.
As in \cite[Theorem 4.1]{DG}, we control the dependence on the
local basis using the Euclidean norm of the coefficients on each
support. For $|S|=d$, the coefficient vector of $A_S$ has Euclidean
norm $\|A_S\|_2$ by Parseval's identity and at most $(K^2-1)^d$ entries.
Since
$1/p_d-1/2=1/(2d)$, H\"older's inequality gives
\[
 \left(\sum_{\operatorname{supp}\alpha=S}
 |\widehat A_{\BB}(\alpha)|^{p_d}\right)^{1/p_d}
 \le \big((K^2-1)^d\big)^{1/(2d)}
 \left(\sum_{\operatorname{supp}\alpha=S}
 |\widehat A_{\BB}(\alpha)|^2\right)^{1/2}
 =\sqrt{K^2-1}\,\|A_S\|_2.
\]
Raising both sides to the power $p_d$ and summing over $S$, we obtain
\begin{equation}\label{coeff}
 \|\widehat A_{\BB}\|_{\ell_{p_d}}
 \le \sqrt{K^2-1}\left(\sum_{|S|=d}\|A_S\|_2^{p_d}\right)^{1/p_d}
 \qquad\left(A=\sum_{|S|=d}A_S\right).
\end{equation}
Combining \eqref{coeff} with the bound obtained from Blei's inequality gives
\[
 \|\widehat A_{\BB}\|_{\ell_{p_d}}
 \le C^d\sqrt{K^2-1}\,K^{(d-1)/4}\|A\|_{\op}
 \le C^d K^{(d+3)/4}\|A\|_{\op}.
\]
Only orthonormality on each support is needed in \eqref{coeff}, so
the bases may vary from site to site. This proves \eqref{exactupper}.
For fixed $K$, taking $d$th roots gives
\[
 C_{d,K}^{1/d}\le CK^{1/4}K^{3/(4d)}.
\]
Since $K^{3/(4d)}\to1$, we obtain $\beta(K)\le CK^{1/4}$.
\hfill$\square$

\section{Proof of Theorem~\ref{finite}}\label{proofB}

Since every operator of exact $d$-support is $d$-local, we have
$C_{d,K}\le C_{\le d,K}$. The reduction in \cite[Theorem 3.11]{DG}
separates the terms of different orders
at a cost independent of $K$. By tensoring with identities we may assume
$n\ge d$. Write $A=\sum_{k=0}^d A^{(k)}$, where
$A^{(k)}=\sum_{|S|=k}A_S$. For $0\le t\le1$ the map
$\Phi_t(X)=tX+(1-t)\tau_K(X)I$ on $M_K$ gives
\[
 P(t)=\Phi_t^{\otimes n}(A)=\sum_{k=0}^d t^k A^{(k)},\qquad
 \|P(t)\|_{\op}\le\|A\|_{\op}.
\]
Indeed, $\Phi_t^{\otimes n}$ is a convex combination of the partial
traces $\mathcal T_E$ of Section~\ref{prelim}. Interpolating at
$0,1/d,\ldots,1$, we get
\[
 P(t)=\sum_{j=0}^d P(j/d)
 \prod_{\substack{0\le l\le d\\l\ne j}}\frac{t-l/d}{j/d-l/d}.
\]
For each $j$, the sum of the absolute values of the coefficients
of the numerator is at most
$\prod_{l\ne j}(1+l/d)\le2^d$. Moreover,
\[
 \prod_{\substack{0\le l\le d\\l\ne j}}
 \left|\frac{j-l}{d}\right|
 =d^{-d}\prod_{l=0}^{j-1}(j-l)\prod_{l=j+1}^d(l-j)
 =\frac{j!(d-j)!}{d^d}.
\]
Comparing coefficients of $t^k$ gives, for $0\le k\le d$,
\[
 \|A^{(k)}\|_{\op}
 \le\sum_{j=0}^d\frac{2^d d^d}{j!(d-j)!}\|A\|_{\op}
 =\frac{4^d d^d}{d!}\|A\|_{\op}\le(4e)^d\|A\|_{\op}.
\]
Since $p_k\le p_d$ for $1\le k\le d$ and $A^{(0)}=\tau(A)I$,
applying \eqref{exactupper}, with an absolute constant $C_0\ge1$,
to each $A^{(k)}$ with $k\ge1$ gives
\begin{align*}
 \|\widehat A_{\BB}\|_{\ell_{p_d}}
 &\le |\tau(A)|+\sum_{k=1}^d C_0^k K^{(k+3)/4}\|A^{(k)}\|_{\op}\\
 &\le (d+1)(4eC_0)^d K^{(d+3)/4}\|A\|_{\op}\\
 &\le (8eC_0)^d K^{(d+3)/4}\|A\|_{\op}.
\end{align*}
Here we used $|\tau(A)|\le\|A\|_{\op}$ and $d+1\le2^d$.

For the lower bound we use the recursive construction in
\cite[Lemmas 3.13--3.14 and proof of Theorem 3.12]{DG}, inspired by
Slote's construction \cite{Slote}; see \cite[Remark 3.16]{DG}.
There are absolute constants $c_0>0$ and
$D\ge1$, an integer $q\ge c_0K$ and traceless Hermitian matrices
$H_1,\ldots,H_q$ orthonormal for $\tau_K$ with the following property.
For every $d\ge1$ there are an integer $n_d\ge d$, a set
$\Lambda\subseteq\{\alpha\in\{0,\ldots,q\}^{n_d}:|\operatorname{supp}\alpha|=d\}$
and a Hermitian operator $V_d\in M_K^{\otimes n_d}$ such that
\[
 \|V_d\|_{\op}\le D^d,\qquad
 V_d=\sum_{\alpha\in\Lambda} u_\alpha H_\alpha,\qquad
 |\Lambda|=N=q^{d(d+1)/2},\qquad |u_\alpha|=N^{-1/2},
\]
where $H_0=I$ and $H_\alpha=\bigotimes_{v=1}^{n_d}H_{\alpha_v}$.
We may take $q$ to be a power of two with $2\le q\le K$.
Indeed, before applying \cite[Lemma 3.14]{DG}, we may restrict
the family in \cite[Lemma 3.13]{DG} to the largest power of two
not exceeding both its cardinality and $K$, decreasing $c_0$ if
necessary.
For the finitely many $K$ for which $c_0K\le1$, choose two orthonormal
traceless Hermitian matrices and enlarge $D$ if necessary, using
$\|X\|_{\op}\le\sqrt K\|X\|_2$ in \cite[Lemma 3.13]{DG}.

The family in \cite[Lemma 3.14]{DG} consists of $q^d$
operators $P_1,\ldots,P_{q^d}$ with pairwise disjoint sets of
nonzero coefficient indices. Each $P_j$ has Hilbert--Schmidt norm
one and $q^{d(d-1)/2}$ nonzero coefficients of equal modulus. At each step of
the construction the old operators are combined by a normalized
Hadamard matrix and tensored with a single $H_a$ on a new site.
Hence no other local matrices occur. Taking $t_j=q^{-d/2}$ in
$\|\sum_j t_jP_j\|_{\op}\le D^d\|t\|_{\ell_2}$ gives
$\|V_d\|_{\op}\le D^d$ for $V_d=q^{-d/2}\sum_j P_j$.
By disjointness, the number of nonzero coefficients of $V_d$ and
their common modulus are, respectively,
\[
 N=q^d q^{d(d-1)/2}=q^{d(d+1)/2},\qquad
 |u_\alpha|=q^{-d/2}q^{-d(d-1)/4}=q^{-d(d+1)/4}=N^{-1/2}.
\]

In these coordinates $\|\widehat{V_d}\|_{\ell_{p_d}}=
N^{1/(2d)}=q^{(d+1)/4}$. A change of the local basis increases
this norm by a factor of order $\sqrt K$ without changing $V_d$.

Put $h=\lfloor(K^2-1)/q\rfloor$. Complete $H_1,\ldots,H_q$ to an
orthonormal basis of the real Hilbert space of traceless Hermitian
matrices. Since $qh\le K^2-1$, we can form $q$ disjoint groups of
$h$ basis elements, with $H_a$ in group $a$. In the span of group
$a$ choose an orthonormal basis $G_{a,1},\ldots,G_{a,h}$ such that
\[
 H_a=h^{-1/2}\sum_{b=1}^h G_{a,b}.
\]
Such a basis is obtained by completing the unit vector
$h^{-1/2}(1,\ldots,1)$ to the rows of an orthogonal matrix.
Together with the unused basis elements and $I$, these matrices form
an orthonormal basis $\BB$ of $M_K$ over $\C$.

Use this same basis at every site. Each $H_\alpha$ in $V_d$ gives
$h^d$ terms. The new coefficient indices arising from different
$\alpha$ are disjoint, because the group containing $G_{a,b}$
determines $a$ and the identity is unchanged. Thus there are
$Nh^d$ nonzero coefficients, all of modulus $(Nh^d)^{-1/2}$. Since
$h\ge(K^2-1)/(2q)$,
\begin{align*}
 C_{d,K}
 &\ge \frac{\|\widehat{V_d}_{\BB}\|_{\ell_{p_d}}}{\|V_d\|_{\op}}
 \ge D^{-d}(Nh^d)^{1/(2d)}
 =D^{-d} q^{(d+1)/4}\sqrt h\\
 &\ge D^{-d}\sqrt{\frac{K^2-1}{2}}\,q^{(d-1)/4}
 \ge c^d K^{(d+3)/4}.
\end{align*}
The last inequality uses $q\ge c_0K$ and
$\sqrt{(K^2-1)/2}\ge\sqrt{3/8}\,K$. \hfill$\square$

\section{A lemma on signed sums}\label{projection}

Let $\MM$ be a unital $C^*$-algebra with a tracial state $\tau$,
that is, a linear functional $\tau\colon\MM\to\C$ satisfying
\[
 \tau(X^*X)\ge0,\qquad \tau(I)=1,\qquad \tau(XY)=\tau(YX)
 \quad(X,Y\in\MM).
\]
Write $|X|=(X^*X)^{1/2}$, $\|X\|_p=\tau(|X|^p)^{1/p}$ for
$p=2,4$, and denote the $C^*$-norm by $\|X\|_{\op}$. Let $\HH$ be the real Hilbert space
obtained by completing the self-adjoint part of $\MM$ for the
inner product $\ip{X}{Y}=\tau(XY)$, after taking the quotient by
the null space if necessary. Write $[X,Y]=XY-YX$.

For $L>0$ consider all families $Y=(Y_1,\ldots,Y_n)$ of the form
\begin{equation}\label{positive}
 Y_i=L\sum_{\epsilon\in\{-1,1\}^n}\epsilon_i M_\epsilon,
 \qquad M_\epsilon\in\MM,\quad M_\epsilon\ge0,\quad
 \sum_\epsilon M_\epsilon=I.
\end{equation}
Denote their closure in $\ell_2^n(\HH)$, the Hilbert space of
$n$-tuples with squared norm $\sum_i\|Y_i\|_2^2$, by $\DD_L$.
It is convex and contains zero. For self-adjoint $D_1,\ldots,D_n$ in $\MM$,
\begin{equation}\label{dual}
 \abs{\sum_i\ip{D_i}{Y_i}}
 \le L\max_{\epsilon_i=\pm1}\nn{\sum_i\epsilon_iD_i}_{\op}
 \qquad(Y\in\DD_L).
\end{equation}
Indeed, for $Y$ as in \eqref{positive}, put
$D_\epsilon=\sum_i\epsilon_iD_i$. Then
\[
 \sum_i\ip{D_i}{Y_i}
 =L\sum_\epsilon \tau(M_\epsilon^{1/2}D_\epsilon M_\epsilon^{1/2}).
\]
The absolute value of each trace is at most
$\tau(M_\epsilon)\|D_\epsilon\|_{\op}$. Summing and passing to the
closure proves \eqref{dual}.

\begin{lemma}\label{proj}
Let $Y$ be the metric projection of a self-adjoint family
$B=(B_1,\ldots,B_n)$ in $\MM$ onto $\DD_L$. Then
\[
 \|B_i-Y_i\|_2\le\frac{1}{2L}
 \left(\|B_i\|_4^2+\left(\sum_j\|[B_i,B_j]\|_2^2\right)^{1/2}\right)
 \qquad(1\le i\le n).
\]
\end{lemma}

\begin{proof}
Write $R=B-Y$. For every $Z\in\DD_L$ the projection inequality gives
\begin{equation}\label{var}
 \sum_j\ip{R_j}{Z_j-Y_j}\le0 .
\end{equation}
Fix $i$ and put $H=B_i$. Since $1-\cos u\le |u|$,
for $h\in\R$ we have
\[
 |h-L\sin(h/L)|\le L\int_0^{|h|/L}(1-\cos u)\,du
 \le\frac{h^2}{2L}.
\]
By functional calculus,
$(H-L\sin(H/L))^2\le H^4/(4L^2)$. Taking traces gives
\begin{equation}\label{sin}
 \|H-L\sin(H/L)\|_2\le\|H\|_4^2/(2L).
\end{equation}

Now put
\[
 t=H/(2L),\qquad T_\pm=(\cos t\pm\sin t)/\sqrt2 .
\]
Thus $T_+^2+T_-^2=I$ and $T_+^2-T_-^2=\sin(2t)$.
Suppose first that $Y$ has the form \eqref{positive}. For each
$\eta\in\{-1,1\}^n$ put
\[
 M'_\eta=T_{\eta_i}
 \left(\sum_{\substack{\epsilon\in\{-1,1\}^n\\
                        \epsilon_j=\eta_j\ (j\ne i)}}M_\epsilon\right)
 T_{\eta_i}.
\]
Since $T_\pm$ are self-adjoint, $M'_\eta\ge0$ and
\[
 \sum_\eta M'_\eta
 =\sum_{\sigma=\pm1}T_\sigma\left(\sum_\epsilon M_\epsilon\right)
 T_\sigma=I .
\]
Thus $Z_j=L\sum_\eta\eta_jM'_\eta$ defines a family $Z\in\DD_L$ with
\begin{align*}
 Z_i&=L\sum_{\sigma=\pm1}\sigma T_\sigma
          \left(\sum_\epsilon M_\epsilon\right)T_\sigma
     =L\sin(H/L),\\
 Z_j&=\sum_{\sigma=\pm1}T_\sigma Y_j T_\sigma
     =\Phi(Y_j)\qquad(j\ne i),
\end{align*}
where $\Phi(X)=T_+XT_++T_-XT_-$.

On expanding the two products in $\Phi$, the mixed terms cancel.
Writing $QX=e^{\ii t}Xe^{-\ii t}$, we obtain
\[
 \Phi(X)=(\cos t)X(\cos t)+(\sin t)X(\sin t)
        =\tfrac12(QX+Q^{-1}X).
\]
The map $Q$ extends to an orthogonal operator on $\HH$, so $\Phi$
is a contraction there. The formula for $Z_i$ is independent of $Y$
and those for $Z_j$, $j\ne i$, are continuous in $Y_j$. Thus $Z$
belongs to $\DD_L$ also when $Y$ is a limit of families of the
form \eqref{positive}.

Since $Y_i=H-R_i$, we have
\[
 Z_i-Y_i=R_i-\big(H-L\sin(H/L)\big).
\]
Substituting this identity and $Z_j=\Phi(Y_j)$ for $j\ne i$
in \eqref{var}, we obtain
\[
 0\ge \sum_j\ip{R_j}{Z_j-Y_j}
 =\|R_i\|_2^2-\ip{R_i}{H-L\sin(H/L)}
   +\sum_{j\ne i}\ip{R_j}{\Phi(Y_j)-Y_j}.
\]
Hence
\begin{equation}\label{errsplit}
 \|R_i\|_2^2\le\ip{R_i}{H-L\sin(H/L)}
                +\sum_{j\ne i}\ip{R_j}{Y_j-\Phi(Y_j)}.
\end{equation}
Since $R_j+Y_j=B_j$, orthogonality of $Q$ and the inequality
$4\ip{x}{y}\le\|x+y\|^2$ give
\begin{align*}
 2\ip{R_j}{Y_j-\Phi(Y_j)}
 &=2\ip{R_j}{Y_j}-\ip{R_j}{QY_j}-\ip{QR_j}{Y_j}\\
 &=\ip{R_j-QR_j}{Y_j-QY_j}\\
 &\le\tfrac14\|B_j-QB_j\|_2^2.
\end{align*}
Differentiating $u\mapsto e^{\ii u t} B_j e^{-\ii u t}$ and integrating
from zero to one gives
\[
 QB_j-B_j=\frac{\ii}{2L}\int_0^1
       e^{\ii u t}[H,B_j]e^{-\ii u t}\,du ,
 \qquad \|QB_j-B_j\|_2\le\frac{\|[H,B_j]\|_2}{2L}.
\]
Thus \eqref{sin} and \eqref{errsplit} yield
\[
 \|R_i\|_2^2\le\frac{\|H\|_4^2}{2L}\|R_i\|_2+
             \frac{1}{32L^2}\sum_j\|[H,B_j]\|_2^2.
\]
The assertion follows from $u^2\le au+b^2\Rightarrow u\le a+b$
for $u,a,b\ge0$.
\end{proof}

Suppose $\theta$ is
a trace-preserving $*$-automorphism of $\MM$ with $\theta^2=\Id$.
Then $\theta$ is an orthogonal involution on $\HH$ and
$P=(\Id-\theta)/2$ is an orthogonal projection. Applying $\theta$
to all the $M_\epsilon$ in \eqref{positive} preserves positivity
and their sum. Thus $(\theta Y_i)_i\in\DD_L$ for $Y\in\DD_L$.
For the metric projection $Y$ of $B$, substitute $Z_i=\theta Y_i$
in \eqref{var}. Since $Z_i-Y_i=-2PY_i$, we get
$\sum_i\ip{B_i-Y_i}{PY_i}\ge0$. Equivalently,
\begin{equation}\label{symmetry}
 \sum_i\ip{PB_i}{Y_i}\ge\sum_i\|PY_i\|_2^2 .
\end{equation}

\begin{lemma}\label{signed}
For $1\le v\le n$ let $P_v=(\Id-\theta_v)/2$, where each
$\theta_v$ is a trace-preserving $*$-automorphism of $\MM$ of
order two. Suppose $B_i=B_i^*\in\MM$, $P_i B_i=B_i$ and
\begin{equation}\label{criterion}
 \|B_i\|_4^2+\left(\sum_j\|[B_i,B_j]\|_2^2\right)^{1/2}
 \le L\|B_i\|_2\qquad(1\le i\le n)
\end{equation}
for some $L>0$. For $\lambda_v\ge0$ put $D_i=\sum_v\lambda_vP_vB_i$.
Then
\[
 \sum_i\lambda_i\|B_i\|_2^2
 \le 4L\max_{\epsilon_i=\pm1}\nn{\sum_i\epsilon_iD_i}_{\op}.
\]
\end{lemma}

\begin{proof}
For the projection $Y$ of Lemma~\ref{proj}, condition
\eqref{criterion} gives $\|B_i-Y_i\|_2\le\|B_i\|_2/2$.
Since $P_iB_i=B_i$, we have
\[
 \|P_iY_i\|_2\ge\|B_i\|_2-\|P_i(B_i-Y_i)\|_2
 \ge\|B_i\|_2-\|B_i-Y_i\|_2\ge\tfrac12\|B_i\|_2.
\]
Apply \eqref{symmetry} to each $P_v$ and retain the term $i=v$.
This gives
\[
 \sum_i\ip{D_i}{Y_i}
 =\sum_v\lambda_v\sum_i\ip{P_vB_i}{Y_i}
 \ge\sum_v\lambda_v\sum_i\|P_vY_i\|_2^2
 \ge\tfrac14\sum_v\lambda_v\|B_v\|_2^2 .
\]
Inequality \eqref{dual} completes the proof.
\end{proof}

\section{A representation by permutations}\label{words}

Put $m=K^2-1$ and let $\mathcal W$ consist of the finite words in
$[m]$ with no two consecutive letters equal, including the empty
word $\varnothing$. On $\FF=\ell_2(\mathcal W)$, with unit
vectors $e_w$, define $s_a$ for $a\in[m]$ by
\[
 s_a e_w=
 \begin{cases}
 e_u,& w=au,\\
 e_{aw},& w\text{ does not begin with }a .
 \end{cases}
\]
The map $s_a$ either adds or removes the first letter $a$, and is
a self-adjoint unitary. Write $\omega=e_\varnothing$.

Let $\mathcal A$ be the unital $C^*$-algebra generated by the
$s_a$ in $\mathcal B(\FF)$, the algebra of bounded linear operators
on $\FF$. Put $\varphi(X)=\ip{X\omega}{\omega}$ for $X\in\mathcal A$. For a product $U$ of the $s_a$,
cancel consecutive equal letters using $s_a^2=I$. If a nonempty
word $w$ remains, then $U\omega=e_w$. Hence
\[
 \varphi(U)=
 \begin{cases}1,&U=I,\\0,&U\ne I.\end{cases}
\]
For products $U,V$ we have $UV=I$ if and only if $VU=I$. Thus
$\varphi(UV)=\varphi(VU)$, and linearity and continuity show
that $\varphi$ is tracial. In particular,
$\varphi(s_a)=0$ and $\varphi(s_as_b)=\delta_{ab}$.

We take one copy of this algebra at each site and let $\MM$ be the
norm-closed algebra on $\FF^{\otimes n}$ generated by the operators
$s_a^{(v)}$ acting as $s_a$ at $v$ and as the identity elsewhere.
The product tracial state on $\MM$ is
\[
 \tau(X)=\ip{X\omega^{\otimes n}}{\omega^{\otimes n}},
 \qquad
 \tau(X_1\otimes\cdots\otimes X_n)=\prod_{v=1}^n\varphi(X_v)
 \quad(X_v\in\mathcal A).
\]
The unitary
$e_w\mapsto(-1)^{|w|}e_w$, where $|w|$ denotes word length, fixes
$\omega$ and conjugates each $s_a$ to $-s_a$. At site $v$ this
conjugation induces a trace-preserving automorphism $\theta_v$ of
$\MM$. On a tensor with at most one letter at each site,
\[
 P_v=\tfrac12(\Id-\theta_v)
\]
retains the tensor if its support contains $v$ and annihilates it
otherwise.

Let $\XX=E_1\times\cdots\times E_r$ for a partition of $[n]$ into
$r$ blocks. Choose an orthonormal basis $I,H_1,\ldots,H_m$ of $M_K$
consisting of Hermitian matrices. For $A=\sum_{S\in\XX} A_S$ write
$\widetilde A$ for the operator obtained by making the substitutions
$H_a\mapsto s_a$ and $I\mapsto I$ in each tensor of the expansion of
$A$. Since the $s_a$ are orthonormal and have trace zero,
\begin{equation}\label{isometry}
 \|\widetilde A_S\|_2=\|A_S\|_2,\qquad
 P_v\widetilde A=\sum_{S\ni v}\widetilde A_S ,
\end{equation}
where $\widetilde A_S$ is the image of $A_S$. In the first identity,
the left norm uses the product trace on $\MM$ and the right norm
the normalized matrix trace.

\begin{lemma}\label{compare}
For $A=\sum_{S\in\XX} A_S$ we have
$\|\widetilde A\|_{\op}\le2^r\|A\|_{\op}$. Moreover, for every
choice of signs,
\[
 \nn{\sum_{v=1}^n\epsilon_v P_v\widetilde A}_{\op}
 \le r\|\widetilde A\|_{\op}.
\]
\end{lemma}

\begin{proof}
We first write the substitution $H_a\mapsto s_a$ as the difference
of two compressions. Regard $M_K$ as a Hilbert space $\mathcal K$
for the normalized Hilbert--Schmidt inner product. Write $f_0=I$,
$f_a=H_a$, and let $\mathcal G$ be $\FF$ with one extra unit vector
$e_*$ orthogonal to $\FF$. Define $U,V\colon\FF\to\mathcal K\otimes
\mathcal G$ by
\[
 Ue_w=f_0\otimes e_w,\qquad
 Ve_{aw}=f_a\otimes e_w\quad(aw\in\mathcal W),\qquad
 V\omega=f_0\otimes e_* .
\]
Each map sends the word basis to an orthonormal family, and the two
ranges are orthogonal.

For $X\in M_K$, define $\pi(X)\in\mathcal B(\mathcal K\otimes\mathcal G)$
by $\pi(X)(Y\otimes g)=XY\otimes g$ for $Y\in\mathcal K$ and
$g\in\mathcal G$. Since $H_af_0=f_a$,
\[
 V^*\pi(H_a)Ue_w=
 \begin{cases}
 e_{aw},&aw\in\mathcal W,\\
 0,&aw\notin\mathcal W.
 \end{cases}
\]
The adjoint of $V^*\pi(H_a)U$ removes the first letter if it is
$a$ and gives zero otherwise. Thus $V^*\pi(H_a)U+U^*\pi(H_a)V=s_a$.
For the isometries $V_\pm=(U\pm V)/\sqrt2$ set
$\Phi_\pm\colon M_K\to\mathcal B(\FF)$,
$\Phi_\pm(X)=V_\pm^*\pi(X)V_\pm$. We have
\[
 \Phi_\pm(I)=I,\qquad \Phi_+(H_a)-\Phi_-(H_a)=s_a.
\]

For $\sigma\in\{-1,1\}^r$ set
\[
 A_\sigma=\left[\bigotimes_{\ell=1}^r
              \bigotimes_{v\in E_\ell}\Phi_{\sigma_\ell}\right](A).
\]
This operator is a compression of $\pi^{\otimes n}(A)$ by a
tensor product of isometries. The unitary map
$\sqrt K\,e_{pq}\mapsto e_p\otimes e_q$ from $\mathcal K$ to
$\C^K\otimes\C^K$ identifies left multiplication by $X$ with
$X\otimes I$. Regrouping the tensor factors, $\pi^{\otimes n}(A)$
is unitarily equivalent to $A\otimes I$ on
$(\C^K)^{\otimes n}\otimes(\C^K\otimes\mathcal G)^{\otimes n}$.
Hence $\|A_\sigma\|_{\op}\le\|\pi^{\otimes n}(A)\|_{\op}
=\|A\|_{\op}$.
For a block $E$ put $\Psi_{E,\pm}=\bigotimes_{v\in E}\Phi_\pm$.
Since $\Phi_+(I)-\Phi_-(I)=0$, the order in which we take tensor
products and differences matters. Indeed, if $u\in E$, $X_u=H_a$
and $X_v=I$ for $v\ne u$, then
\[
 (\Psi_{E,+}-\Psi_{E,-})\left(\bigotimes_{v\in E}X_v\right)
 =\big(\Phi_+(H_a)-\Phi_-(H_a)\big)^{(u)}
 =s_a^{(u)},
\]
where the superscript indicates that the other factors are identities.
Here we used $\Phi_+(I)=\Phi_-(I)=I$ at every $v\ne u$.
Each elementary tensor in the expansion of $A$ has exactly one
such $u$ in each block. Grouping the factors by blocks, we get
\begin{align*}
 \widetilde A
 &=\left[\bigotimes_{\ell=1}^r
   \big(\Psi_{E_\ell,+}-\Psi_{E_\ell,-}\big)\right](A)\\
 &=\sum_{\sigma\in\{-1,1\}^r}
              \sigma_1\cdots\sigma_r A_\sigma .
\end{align*}
Consequently $\|\widetilde A\|_{\op}\le
\sum_\sigma\|A_\sigma\|_{\op}\le 2^r\|A\|_{\op}$.
This proves the first estimate. For the second, in a fixed block
$E_\ell$ apply $\theta_v$ at the sites where $\epsilon_v=-1$.
Since each support meets $E_\ell$ once, the result is
$\sum_{v\in E_\ell}\epsilon_v P_v\widetilde A$ and has the same
norm as $\widetilde A$. Sum over the $r$ blocks.
\end{proof}

In each block $E_\ell$ use the index $u=(v,a)\in E_\ell\times[m]$
and write $s_u=s_a^{(v)}$. Let $\mathcal V$ be the real linear span
of the tensors
\[
 S_\alpha=s_{\alpha_1}\cdots s_{\alpha_r},\qquad
 \alpha\in\prod_{\ell=1}^r(E_\ell\times[m]).
\]
They are self-adjoint and orthonormal for $\tau$. The image of a
Hermitian $A=\sum_{S\in\XX}A_S$ lies in $\mathcal V$, because
its coefficients in a Hermitian orthonormal basis are real.

\begin{lemma}\label{fourth}
For $F,G\in\mathcal V$ we have
\begin{align}
 \|F\|_4^4&\le 3^r\|F\|_2^4,\label{f4}\\
 \|[F,G]\|_2^2&\le 2\cdot3^r\sum_{v=1}^n
                    \|P_vF\|_2^2\|P_vG\|_2^2.\label{comm}
\end{align}
\end{lemma}

\begin{proof}
Let $\epsilon_u$ be independent random signs indexed by the pairs
$u=(v,a)$, and put $\epsilon_\alpha=\prod_{\ell=1}^r
\epsilon_{\alpha_\ell}$. For $F=\sum_\alpha f_\alpha S_\alpha$
write $F^\circ=\sum_\alpha |f_\alpha|\epsilon_\alpha$.
Lemma~\ref{sign} gives
\[
 \E(F^\circ)^4\le3^r\left(\sum_\alpha|f_\alpha|^2\right)^2
 =3^r\|F\|_2^4.
\]

The trace of a product of four tensors is either zero or one. To
have trace one, the word at each site must cancel completely. Each
letter at each site must then occur an even number of times. Thus
\begin{equation}\label{parity}
 0\le\tau(S_\alpha S_\beta S_\gamma S_\delta)
 \le\E(\epsilon_\alpha\epsilon_\beta\epsilon_\gamma\epsilon_\delta).
\end{equation}
Expanding $\tau(F^4)$ and taking absolute values of the coefficients
gives $\tau(F^4)\le\E(F^\circ)^4$. This proves \eqref{f4}.

Since $F$ and $G$ are self-adjoint, traciality gives
\begin{align*}
 \|[F,G]\|_2^2
 &=\tau\big((GF-FG)(FG-GF)\big)\\
 &=\tau(GF^2G)+\tau(FG^2F)-\tau(GFGF)-\tau(FGFG)\\
 &=2\tau(F^2G^2)-2\tau(FGFG).
\end{align*}
For $G=\sum_\gamma g_\gamma S_\gamma$, the term in $\tau(F^2G^2)-\tau(FGFG)$
with indices $\alpha,\beta,\gamma,\delta$ is
$f_\alpha f_\beta g_\gamma g_\delta$ times
\[
 \tau(S_\alpha S_\beta S_\gamma S_\delta)
 -\tau(S_\alpha S_\gamma S_\beta S_\delta).
\]
The absolute difference of these two traces is at most the right
side of \eqref{parity}. Moreover, it is zero unless some site occurs
in all four tensors. Indeed, a site occurring once or three times
gives trace zero in both products. At a site occurring twice, the
trace of the two letters is independent of their order.

For $\eta\in\{\alpha,\beta,\gamma,\delta\}$ let $S(\eta)$ denote
the set of sites of $S_\eta$ and put
\[
 J=S(\alpha)\cap S(\beta)\cap S(\gamma)\cap S(\delta).
\]
Thus the absolute contribution of the four indices is at most
\[
 |f_\alpha f_\beta g_\gamma g_\delta|\,
 \E(\epsilon_\alpha\epsilon_\beta\epsilon_\gamma\epsilon_\delta)
 \sum_{v=1}^n \mathbf{1}_{\{v\in J\}} .
\]
Indeed, the contribution vanishes when $J$ is empty. Otherwise the
sum equals $|J|\ge1$, and the expectation is either zero or one.
Counting a quadruple once for each common site therefore gives
an upper bound.

For fixed $v$, the condition $v\in J$ restricts each of the four
indices to tensors containing $v$. In particular,
\[
 (P_vF)^\circ=\sum_{\alpha:\,v\in S(\alpha)}
 |f_\alpha|\epsilon_\alpha ,
 \qquad
 (P_vG)^\circ=\sum_{\gamma:\,v\in S(\gamma)}
 |g_\gamma|\epsilon_\gamma .
\]
Summing first over the four indices and then over $v$, we obtain
by Cauchy--Schwarz
\begin{align*}
 \tfrac12\|[F,G]\|_2^2
 &\le\sum_v \E\left[((P_vF)^\circ)^2((P_vG)^\circ)^2\right]\\
 &\le\sum_v \left(\E((P_vF)^\circ)^4\right)^{1/2}
             \left(\E((P_vG)^\circ)^4\right)^{1/2}\\
 &\le3^r\sum_v\|P_vF\|_2^2\|P_vG\|_2^2 .
\end{align*}
This proves \eqref{comm}.
\end{proof}

\section{Proof of Theorem~\ref{weighted}}\label{proofC}

For $A=\sum_{|S|=r}A_S$ put $a_S=\|A_S\|_2$. By definition,
\[
 W(a)=\max\left\{\sum_{|S|=r} a_S b_S\ \colon\
 b_S\ge0,\quad \sum_{S\ni v}b_S^2\le1\quad(v\in[n])\right\}.
\]
By homogeneity in $b$, the assertion is equivalent to
$W(a)\le C^r\|A\|_{\op}$. The map $A\mapsto W(a)$ is a seminorm
since it is the supremum of the seminorms
$A\mapsto\sum_S b_S\|A_S\|_2$ over admissible $b$.
By Lemma~\ref{blocks} it suffices to consider $A=\sum_{S\in\XX}A_S$,
where $\XX=E_1\times\cdots\times E_r$. We first suppose that $A$
is Hermitian.

For this family of supports Lemma~\ref{weights} gives a maximizing
array $b$ and numbers $\lambda_v\ge0$. Writing
$l_S=\sum_{v\in S}\lambda_v$, we have
\[
 a_S=l_Sb_S,\qquad W(a)=\sum_v\lambda_v,\qquad
 \sum_{S\ni v}b_S^2=1\quad\text{whenever }\lambda_v>0.
\]
We take $b_S=0$ when $a_S=0$.
Under the substitution $H_a\mapsto s_a$ of Section~\ref{words},
$P_v$ retains precisely the components whose supports contain $v$.
Lemma~\ref{compare} therefore gives a bound for the signed sums of
$D_i=P_i\widetilde A$. To express $D_i$ in the form required by
Lemma~\ref{signed}, put
\[
 F=\sum_{S\in\XX}F_S,\qquad F_S=
 \begin{cases}
  \widetilde A_S/l_S,&a_S>0,\\
  0,&a_S=0.
 \end{cases}
\]
Since $l_S>0$ whenever $a_S>0$, these operators are well defined.
By \eqref{isometry}, $\|F_S\|_2=b_S$. Moreover,
\[
 \widetilde A=\sum_S l_SF_S=\sum_v\lambda_v P_v F.
\]
For each site $i$ put $B_i=P_iF$. Then $B_i\in\mathcal V$ and
$P_iB_i=B_i$. The automorphisms $\theta_v$ act on distinct tensor factors and
therefore commute, as do the projections $P_v=(\Id-\theta_v)/2$. Hence
\[
 D_i=P_i\widetilde A=\sum_v\lambda_v P_v P_i F
     =\sum_v\lambda_v P_v B_i .
\]
Orthogonality and \eqref{opt} give
\[
 \|B_i\|_2^2=\sum_{S\ni i}b_S^2\le1,\qquad
 \|B_i\|_2^2=1\ \text{if }\lambda_i>0 .
\]
Thus the left side of the inequality in Lemma~\ref{signed} is
$\sum_i\lambda_i\|B_i\|_2^2=W(a)$.

For fixed $v$, each $S$ containing $v$ occurs in $P_v B_i$ for
exactly the $r$ choices $i\in S$. Therefore
\[
 \sum_i\|P_vB_i\|_2^2=r\sum_{S\ni v}b_S^2\le r,\qquad
 \sum_v\|P_vB_i\|_2^2=r\|B_i\|_2^2 .
\]
The second identity counts the same terms with $i$ fixed. By
Lemma~\ref{fourth} we obtain
\begin{align*}
 \sum_j\|[B_i,B_j]\|_2^2
 &\le2\cdot3^r\sum_v\|P_vB_i\|_2^2\sum_j\|P_vB_j\|_2^2\\
 &\le2r^2\,3^r\|B_i\|_2^2 .
\end{align*}
Also $\|B_i\|_4^2\le3^{r/2}\|B_i\|_2^2\le3^{r/2}\|B_i\|_2$.
Hence \eqref{criterion} holds with $L=(1+\sqrt2\,r)3^{r/2}$.

Lemmas~\ref{signed} and~\ref{compare} now give
\[
 W(a)\le4L\max_{\epsilon_i=\pm1}
          \nn{\sum_i\epsilon_i P_i\widetilde A}_{\op}
 \le4Lr\|\widetilde A\|_{\op}
 \le4Lr\,2^r\|A\|_{\op}\le C^r\|A\|_{\op}.
\]
Since the partial traces in Lemma~\ref{blocks} preserve
self-adjointness, the estimate extends to every Hermitian operator
of exact $r$-support, with the additional factor $(2e)^r$ absorbed
into $C^r$.

For an arbitrary $A$ of exact $r$-support write $A=H+\ii G$, where
$H=(A+A^*)/2$ and $G=(A-A^*)/(2\ii)$. Since $(A^*)_S=(A_S)^*$,
both $H$ and $G$ have exact $r$-support. For every admissible $b$,
\begin{align*}
 \sum_S b_S\|A_S\|_2
 &\le\sum_S b_S\|H_S\|_2+\sum_S b_S\|G_S\|_2\\
 &\le C^r(\|H\|_{\op}+\|G\|_{\op})
 \le 2C^r\|A\|_{\op}.
\end{align*}
Taking the maximum over $b$ completes the proof.\hfill$\square$

\par\medskip\begingroup\small
\noindent\emph{Funding.}
D. M. Pellegrino was supported by CNPq grant \mbox{305807/2025-0}.
\mbox{E. V. Teixeira} acknowledges support from the Grayce B. Kerr Chair funds
at Oklahoma State University and from the DARPA Exponentiating Mathematics
(ExpMath) program under Agreement No.~HR0011262E029.

\smallskip\noindent\emph{Declaration on the use of generative AI.}
We used ChatGPT (OpenAI), in part within the framework of the DARPA
Exponentiating Mathematics (ExpMath) program, to explore mathematical
ideas, develop and check proofs, and prepare and revise the manuscript.
In parallel, we formalized the estimates for exact support in Lean.
We take full responsibility for the contents of this article.

\smallskip\noindent\emph{Formal verification.}
We verified in Lean~4.19 the upper bound for $\beta(K)$ in
Theorem~\ref{main} and both bounds for $C_{d,K}$ in
Theorem~\ref{finite}. The source files
and verification logs are available at
\url{https://github.com/dmpellegrino/PeTe/tree/main/Qudit-BH-Lean}.

\smallskip\noindent\emph{Competing interests.}
The authors have no competing interests to declare.

\smallskip\noindent\emph{Data availability.}
No datasets were generated or analyzed in this study.\par
\endgroup


\begin{thebibliography}{99}
\bibitem{BSVZ}
L. Becker, J. Slote, A. Volberg and H. Zhang,
\emph{Approximating the operator norm of local Hamiltonians via few quantum states},
\arxiv{2509.11979} (2025).
\bibitem{Blei}
R. C. Blei, \emph{Fractional Cartesian products of sets},
Ann. Inst. Fourier (Grenoble) \textbf{29} (1979), no.~2, 79--105.
\bibitem{BH}
H. F. Bohnenblust and E. Hille, \emph{On the absolute convergence of
Dirichlet series}, Ann. of Math. (2) \textbf{32} (1931), 600--622.
\bibitem{DG}
A. Defant and D. Galicer, \emph{Intrinsic Bohnenblust--Hille inequalities
for local qudit systems}, \arxiv{2609.13084v3} (2026).
\bibitem{DGMMM}
A. Defant, D. Galicer, M. Mansilla, M. Masty\l{}o and S. Muro,
\emph{Support-sensitive Bohnenblust--Hille inequalities and local
invariants on Hamming schemes}, \arxiv{2607.05594} (2026).
\bibitem{DMP}
A. Defant, M. Masty\l{}o and A. P\'erez,
\emph{On the Fourier spectrum of functions on Boolean cubes},
Math. Ann. \textbf{374} (2019), 653--680.
\bibitem{EI}
A. Eskenazis and P. Ivanisvili,
\emph{Learning low-degree functions from a logarithmic number of random queries},
Proceedings of the 54th Annual ACM SIGACT Symposium on Theory of Computing
(STOC 2022), 203--207.
\bibitem{HCP}
H.-Y. Huang, S. Chen and J. Preskill, \emph{Learning to predict
arbitrary quantum processes}, PRX Quantum \textbf{4} (2023), 040337.
\bibitem{KSVZ}
O. Klein, J. Slote, A. Volberg and H. Zhang,
\emph{Quantum and classical low-degree learning via a dimension-free Remez inequality},
15th Innovations in Theoretical Computer Science Conference (ITCS 2024),
LIPIcs, vol.~287 (2024), Art.~69, 69:1--69:22.
\bibitem{NPSR}
D. N\'u\~nez-Alarc\'on, D. Pellegrino, J. B. Seoane-Sep\'ulveda and
D. M. Serrano-Rodr\'iguez,
\emph{There exist multilinear Bohnenblust--Hille constants
$(C_n)_{n=1}^{\infty}$ with $\lim_{n\to\infty}(C_{n+1}-C_n)=0$},
J. Funct. Anal. \textbf{264} (2013), 429--463.
\bibitem{RWZ}
C. Rouz\'e, M. Wirth and H. Zhang,
\emph{Quantum Talagrand, KKL and Friedgut's theorems and the learnability
of quantum Boolean functions}, Comm. Math. Phys. \textbf{405} (2024), Art.~95.
\bibitem{Slote}
J. Slote, \emph{Dense Hamiltonians at the Parseval limit: The
noncommutative BH constant is exponential and the quantum FEI
conjecture is false}, \arxiv{2608.01424} (2026).
\bibitem{SVZcyclic}
J. Slote, A. Volberg and H. Zhang,
\emph{Bohnenblust--Hille inequality for cyclic groups},
Adv. Math. \textbf{452} (2024), Article 109824.
\bibitem{SVZ}
J. Slote, A. Volberg and H. Zhang, \emph{Noncommutative
Bohnenblust--Hille inequality for qudit systems}, \arxiv{2406.08509} (2024).
\bibitem{VZ}
A. Volberg and H. Zhang, \emph{Noncommutative Bohnenblust--Hille
inequalities}, Math. Ann. \textbf{389} (2024), 1657--1676.
\bibitem{Watrous}
J. Watrous, \emph{The Theory of Quantum Information},
Cambridge University Press, Cambridge, 2018.
\end{thebibliography}
\end{document}